\documentclass[12pt,twoside]{amsart}
\usepackage{amssymb}
\usepackage{amscd}
\usepackage[abbrev,alphabetic]{amsrefs}
\usepackage{hyperref}
\usepackage{comment}
\usepackage{array,multirow,tabularx,longtable}
\usepackage{tikz}
\usetikzlibrary{cd}
\usepackage{here}
\usepackage{multirow}
\usepackage{graphicx} 

\usepackage[margin=1.25in]{geometry}

\usepackage{fancybox}
\usepackage{ascmac}
\usepackage{todonotes}
\usepackage{enumitem}

\makeatletter
\@addtoreset{step}{thm}
\makeatother

\makeatletter
\@addtoreset{step}{lem}
\makeatother

\makeatletter
\@addtoreset{step}{prop}
\makeatother

\title[Boundedness of $\varepsilon$-klt del Pezzo surfaces]
{Boundedness of $\varepsilon$-klt del Pezzo surfaces over imperfect fields} 
\author{Shikha Bhutani, Hiromu Tanaka, Joe Waldron} 
\subjclass[2020]{14J45, 
14J30, 
14G17
}
\keywords{del Pezzo surfaces, imperfect fields.}
\address{Department of Mathematics, Michigan State University, East Lansing, MI, USA}
\email{bhutani4@msu.edu}
\address{Department of Mathematics, 
Graduate School of Science, 
Kyoto University, 
Kyoto 606-8502, JAPAN} 
\email{tanaka.hiromu.7z@kyoto-u.ac.jp}
\address{Department of Mathematics, Michigan State University, East Lansing, MI, USA}
\email{waldro51@msu.edu}
\newcommand{\Coeff}[0]{\operatorname{Coeff}}

\newcommand{\reg}[0]{\operatorname{reg}}

\newcommand{\NE}[0]{\operatorname{NE}}
\newcommand{\red}[0]{\operatorname{red}}

\newcommand{\Spec}[0]{\operatorname{Spec}}

\newcommand{\Bs}[0]{\operatorname{Bs}}
\newcommand{\Supp}[0]{\operatorname{Supp}}

\newcommand{\mult}[0]{\operatorname{mult}}
\newcommand{\Ex}[0]{\operatorname{Ex}}

\newtheorem{thm}{Theorem}[section]
\newtheorem{lem}[thm]{Lemma}
\newtheorem{cor}[thm]{Corollary}
\newtheorem{prop}[thm]{Proposition}
\newtheorem{claim}[thm]{Claim}    
    
\newtheorem*{claim*}{Claim}         
\newtheorem{step}{Step}

\theoremstyle{definition}

\newtheorem{dfn}[thm]{Definition}

\newtheorem{rem}[thm]{Remark}

\renewcommand{\labelenumi}{\textup{(\arabic{enumi})}}

\makeatletter
  
  \@addtoreset{equation}{thm}
  \makeatother

\newcommand{\cD}{\mathcal{D}}
\newcommand{\cE}{\mathcal{E}}

\newcommand{\cH}{\mathcal{H}}
\newcommand{\cI}{\mathcal{I}}

\newcommand{\cL}{\mathcal{L}}

\newcommand{\cY}{\mathcal{Y}}

\newcommand{\wt}{\widetilde}
\newcommand{\ol}{\overline}

\newcommand{\MO}{\mathcal{O}}

\newcommand{\Q}{\mathbb{Q}}
\newcommand{\Z}{\mathbb{Z}}

\renewcommand{\P}{\mathbb{P}}

\renewcommand{\P}{\mathbb{P}}
\begin{document}

\maketitle

\begin{abstract}
We prove that $\epsilon$-lc weak del Pezzo surfaces over an F-finite field 
are bounded. 
\end{abstract}

\tableofcontents

\section{Introduction}
Fano varieties form one of the fundamental classes of varieties in algebraic geometry. 
They arise naturally as the building blocks of the minimal model program: the generic 
fibres of Mori fibre spaces are Fano varieties. 
One of their remarkable properties is boundedness under uniform control of 
singularities. 
More precisely, the Borisov--Alexeev--Borisov (BAB, for short) conjecture predicts that $\epsilon$-klt Fano varieties of a fixed dimension 
form a bounded family. 
Over algebraically closed fields of characteristic zero, this was established by 
Birkar \cite{Bir21}.

In dimension two, the BAB conjecture over algebraically closed fields of positive 
characteristic was established by Alexeev \cite{Ale94}. 
The purpose of this paper is to extend this result to imperfect fields. 
Our main theorem is the following.
\begin{thm}[Theorem \ref{t BAB main}]\label{intro BAB main}
Fix $e_0>0$ and $\epsilon>0$. 
Then $\epsilon$-lc log weak del Pezzo surfaces 
$(X, \Delta)$ over fields $k$ of characteristic $p>0$ 
such that $[k:k^p] \leq p^{e_0}$ and 
the nonzero coefficients of $\Delta$ are contained 
in the interval $[\epsilon, 1-\epsilon]$ are log bounded.

\end{thm}

\begin{rem}
It is well known that the coefficient condition on $\Delta$ can not be dropped from the statement (Remark \ref{r lower bound is needed}). 
Moreover, the assumption on the base fields cannot be removed. 
Indeed, in characteristics two and three, there exist unbounded families of regular 
del Pezzo surfaces over non-$F$-finite fields \cite{Tan26}. 
\end{rem}

One motivation for extending BAB to imperfect fields comes from its possible application 
to higher-dimensional Fano varieties. 
Let $K$ be an algebraically closed field of characteristic $p>0$ and 
assume  that an 
$\epsilon$-klt Fano variety $V$ admits a Mori fibre space
$$
\pi:V\longrightarrow B
$$
of relative dimension two. 
Then the generic fibre $V_\eta$ is an $\epsilon$-klt del Pezzo surface over the function 
field $K(B)$, which is in general imperfect. 
Induction on dimension through Mori fibre spaces plays an important role in Birkar's 
proof of BAB in characteristic zero. 
We therefore expect that Theorem~\ref{intro BAB main} may provide a useful ingredient 
for studying BAB for higher-dimensional varieties over algebraically closed fields of 
positive characteristic.
Moreover, the assumption on the base field in Theorem~\ref{intro BAB main} is naturally satisfied 
in this situation. 
Indeed, the base field  $k:=K(B)$ of the generic fibre $V_{\eta}$ satisfies 
$$
[k:k^p]=[K(B):K(B)^p]=p^{\dim B}\leq p^{\dim V}.
$$
\subsection{Outline of the proof}

Fix $\epsilon>0$ and a field $k$ of characteristic $p>0$ with 
$[k:k^p]<\infty$. 
For simplicity, we here overview the proof of 
the boundedness of $\epsilon$-lc weak del Pezzo surfaces over $k$. 

Let $X$ be an $\epsilon$-lc weak del Pezzo surface over $k$. 
Take the minimal resolution $f: Y \to X$ of $X$ and 
run a $K_Y$-MMP $g: Y \to Z$. 
Let $\Delta_Y$ be the $f$-exceptional effective $\Q$-divisor $\Delta_Y$ defined by $K_Y +\Delta_Y = f^*K_X$. 
Set $\Delta_Z := g_*\Delta_Y$. 
Then each of $-(K_Y+\Delta_Y)$ and $-(K_Z+\Delta_Z)$ is nef and big. 
In particular, there is a $K_Z$-Mori fibre space $\pi : Z \to B$. 
The proof consists of the following three steps: 
\begin{enumerate}
\renewcommand{\labelenumi}{(\roman{enumi})}
\item Existence of a very ample divisor $H_Z$ on $Z$ such that $K_Z + H_Z$ is nef and $H_Z^2$ is uniformly bounded. 
\item Existence of a very ample divisor $H_Y$ on $Y$ such that $K_Y + H_Y$ is nef and $H_Y^2$ is uniformly bounded. 
\item Log boundedness of $(Y, \Ex(f))$.
\end{enumerate}

\medskip

(i) The first step is to find a very ample Cartier divisor $H_Z$ on $Z$ such that $K_Z+H_Z$ is nef and $H_Z^2$ is uniformly bounded. 
It is easy to find a constant $v_0>0$ satisfying $K_Z^2 \leq v_0$. 
If $-K_Z$ is ample, then we are done just by setting $H_Z := -12K_Z$ 
\cite{Tan24}. 

In what follows, we explain only the case when $-K_Z$ is not nef. 
In particular, $\dim B =1$ and 
we can find the prime divisor $\Gamma$ on $Z$ such that 
$\Gamma$ generates the extremal ray not corresponding to $\pi: Z \to B$. 
As $d_{\Gamma} :=[k_{\Gamma} : k]$ is bounded and $\Gamma$ is a conic on $\P^2_{k_{\Gamma}}$, we can find a bounded closed point $P$ on $\Gamma$ (i.e., $[k_P:k]$ is bounded). 
For the image $Q := \pi(P) \in B$ and the fibre $F := \pi^*Q$, 
we set 
$$
A_Z := -K_Z + (2n+1)F
$$
for the positive integer $n$ satisfying $\Gamma^2 = -d_{\Gamma}n$. 
It is easy to see that $n \leq 2/\epsilon$. 
Then 
$$
A_Z^2 = (-K_Z+(2n+1)F)^2  = K_Z^2 - (4n+2) K_Z \cdot F \leq 8 d_{\Gamma} +(8n+4)[k_P:k]. 
$$
We see that $A_Z$ is ample, because  
$$
A_Z \cdot \Gamma \geq (-K_Z + nF) \cdot \Gamma 
=
-d_\Gamma(n-2)+nm_\Gamma [k_Q:k] \geq
-d_\Gamma(n-2)+nd_\Gamma
=
2d_\Gamma>0,
$$
where $m_{\Gamma} := [K(\Gamma):K(B)]$. 
Then the required divisor $H_Z$ will be  obtained by setting $H_Z := n_0A_Z$ for some suitable fixed integer $n_0>0$. 
It is enough to find a constant $n_1>0$ such that $|n_1A_Z|$ is base point free. 
By using the exact sequence 
$$
H^0(Z, \MO_Z(4A_Z)) \to H^0(F, \MO_Z(4A_Z)|_F) \to 
H^1(Z, \MO_Z(4A_Z-F))=0
$$ 
$|4A_Z|$ is base point free around $F$. 
After taking a multiplication with a fixed integer $n_2>0$, 
a similar argument shows that $|4n_2A_Z|$ has no fixed part. 
Again by taking a fixed multiple, we see that $|4n_2n_3 A_Z|$ is base point free. 

\medskip

(ii) The second step is to find a very ample Cartier divisor $H_Y$ on $Y$ such that $K_Y+H_Y$ is nef and $H_Y^2$ is uniformly bounded. 
The MMP $g: Y \to Z$ is explicitly written as follows:
$$
g: Y := Y_{\ell} \xrightarrow{\sigma_{\ell-1}} Y_{\ell-1} 
\xrightarrow{\sigma_{\ell-2}}  \cdots \xrightarrow{\sigma_2} Y_2 \xrightarrow{\sigma_1} Y_1=:Z, 
$$
where each $\sigma_i : Y_{i+1} \to Y_{i}$ is the blowup 
at a closed point $P_{i}$. 
Based on the idea from \cite{BM24}, 
we can check that (a) and (b) hold.  
\begin{enumerate}
\item[(a)] $\rho(Y) \leq \rho_0$ for some constant $\rho_0>0$. 
\item[(b)] $[k_{P_{i}} : k ] \leq d_0$ for some constant $d_0>0$. 
\end{enumerate}
We define $H_{Y_1}, H_{Y_2}, ..., H_{Y_{\ell}}$ and $H_Y$ by the following recursive conditions: 
$$
H_{Y_1} := H_Z, \qquad 
H_{Y_{i+1}} := (d_0+1) \sigma^*_iH_{Y_{i}} -E_{i+1}, \qquad 
H_Y := H_{Y_{\ell}}. 
$$
Then it is easy to see that $H_{Y_i}$ is very ample. 
Each $K_{Y_i}+ H_{Y_i}$ is nef by 
$$
K_{Y_{i+1}} + H_{Y_{i+1}} = (\sigma^*_iK_{Y_{i}} +E_{i+1}) + ( (d_0+1) \sigma^*_iH_{Y_{i}} -E_{i+1})
= \sigma^*_i(K_{Y_{i}} + H_{Y_i} + d_0H_{Y_i}). 
$$
We have 
$$
H_{Y_{i+1}}^2 = ( (d_0+1) \sigma^*_iH_{Y_{i}} -E_{i+1})^2 = (d_0+1)^2 H^2_{Y_{i}} +E_{i+1}^2 \leq 
(d_0+1)^2 H^2_{Y_{i}}, 
$$
which implies $H_Y^2 = H_{Y_{\ell}}^2 \leq  ((d_0+1)^2)^{\ell-1} H_{Y_1}^2 
\leq (d_0+1)^{2\rho_0} H_Z^2$.

(iii) To prove the boundedness of $X$, 
we establish the log boundedness of $(Y, \Ex(f))$. 
Here we only overview how to prove the log boundedness of $(Y, \Delta_Y)$. 
Let $H_Y$ be as in (ii). 
Fix a prime divisor $C \subset \Supp \Delta_Y$. 
It is enough to prove that 
there are finitely many possibilities for the following 
Hilbert polynomials: 
$$
\chi(Y, tH_Y)= \chi(Y, \MO_Y) + \frac{1}{2}tH_Y \cdot (tH_Y -K_Y). 
$$
$$
\chi(C, tH_Y|_C) = \chi(C, \MO_C) + tH_Y \cdot C. 
$$

Let us first treat the latter one $\chi(C, tH_Y|_C)$. 
For the coefficient $b$ of $C$ in $\Delta_Y$, 
we have 
$$
bC \cdot H_Y \leq \Delta_Y \cdot H_Y \leq (-K_Y)\cdot H_Y \leq H_Y^2. 
$$
Since there is a constant integer $m_0>0$ such that $m_0K_X$ is Cartier, 
we obtain $b \geq 1/m_0$, which implies that $C \cdot H_Y \leq m_0 H_Y^2$. 
By using the condition that $-(K_Y+\Delta_Y)$ is nef, we can check that 
$$
h^1(C, \MO_C) \leq (H_Y \cdot C)^2 +2 H_Y \cdot C. 
$$ 
These, together with $h^0(C, \MO_C) \leq H_Y \cdot C$, imply that there are only finitely many possibilities for 
$\chi(C, tH_Y|_C)$.

\medskip

Then it remains to show that there are only finitely many possibilities 
for $\chi(Y, tH_Y)$. 
By $0<H_Y \cdot (-K_Y) \leq H_Y^2$, it is enough to prove that $h^1(Y, \MO_Y)$ is uniformly bounded. 
Although the proof of this part is quite simple, the resulting bound 
does not seem to appear in the existing literature. 
Following the same argument as in 
\cite{KT26}, we can prove the following result:

\begin{lem}\label{intro vanish -4A}
Let $X$ be a projective normal $\Q$-factorial surface and 
let $A$ be a nef and big Cartier divisor. 
Then the following hold: 
\begin{enumerate}
\item $K_X+3A$ is pseudo-effective. 
\item If $K_X$ is not big, then $H^1(X, -nA)=0$ for every integer $n \geq 4$. 
\end{enumerate}
\end{lem}

It follows from the above lemma that  $H^1(Y, -4H_Y)=0$.  
This, together with the Riemann-Roch theorem, implies 
$$ 
0 \leq \chi(Y, -4H_Y) 
= \chi(Y, \MO_Y) + \frac{1}{2}(-4H_Y) \cdot 
( -4H_Y  - K_Y) \leq  \chi(Y, \MO_Y)+8 H_Y^2. 
$$
Therefore, $h^1(Y, \MO_Y) \leq 1+8H_Y^2$. 
As the right-hand side $1+8H_Y^2$ 
is uniformly bounded, so is the left-hand side $h^1(Y, \MO_Y)$. 

\begin{rem}
The above proof builds on the strategy developed in \cite{BM24}. 
We point out, however, that 
their argument seems to contain a logical gap  
in \cite[Proposition 5.11]{BM24} (cf.\ Remark \ref{r BM gap}), which corresponds to the part (ii) explained above. 
In particular, 
our proof also provides a complete proof in the geometrically integral case.

\end{rem}

\subsection*{AI Statement}
ChatGPT-5.6 Sol was used in iterative discussions to explore mathematical ideas and develop proofs in this paper.  ChatGPT-6.2 Astra was used for proofreading.  Waldron acknowledges a grant of access through OpenAI's ChatGPT for Academic Researchers program.

\subsection{Acknowledgments} Bhutani and Waldron were supported by NSF CAREER Grant DMS \#2440240, NSF Grant DMS \#2401279.
Tanaka was supported by JSPS KAKENHI Grant numbers JP23K22383 and JP23K03028.

\section{Preliminaries}

\subsection{Notation}\label{ss-notation}

In this subsection, we summarise notation we will use in this paper. 

\begin{enumerate}
    \item Throughout this article, $p$ denotes a prime number, 
    $k$ denotes a  field of characteristic $p>0$, and 
    we work over $k$ (i.e., we work within the category of $k$-schemes) unless otherwise specified.
\item We will freely use the notation and terminology in \cite{Har77} 
and \cite{Kol13}. 

\item 
For a scheme $X$, its {\em reduced structure} $X_{\red}$ 
is the reduced closed subscheme of $X$ such that the induced morphism 
$X_{\red} \to X$ is surjective. 
\item For an integral scheme $X$, 
we define the {\em function field} $K(X)$ of $X$ 
as $\MO_{X, \xi}$ for the generic point $\xi$ of $X$. 
 
\item 
We say that $X$ is a {\em variety} (over $k$) if 
$X$ is an integral separated scheme which is of finite type over $k$. 
We say that $X$ is a {\em curve}  
(resp. a {\em surface}) 
if $X$ is a variety of dimension one (resp. two). 
\item 
For a variety $X$ over a field $k$, 
its normalisation is denoted by $X^N$. 
For a projective variety $X$, we set $k_X := H^0(X, \MO_X)$. 
\item For a field $k$, 
$\overline k$ (resp. $k^{{\rm sep}}$) 
denotes the algebraic closure (resp. separable closure) of $k$. 
\item For an $\mathbb{F}_p$-scheme $X$ we denote by $F_X \colon X \to X$ the {\em absolute Frobenius morphism}. 

\item If $k \subset k'$ is a field extension and $X$ is a $k$-scheme, we set 
$X_{k'} := X \times_k k' := X \times_{\Spec\,k} \Spec\,k'$. 
\item 
Given a $\Q$-divisor $\Delta$ on a normal variety $X$ and its irreducible decomposition $\Delta= \sum_{i \in I} \delta_i \Delta_i$, 
we set $\Coeff(\Delta) := \{ \delta_i \,|\, i \in I, \delta_i \neq 0\}$. 
In particular, $0 \not\in \Coeff(\Delta)$ and $\Coeff(0) = \emptyset$. 
\item 
We say that a set $\mathcal{S}$ of pairs on normal projective varieties is {\em log bounded} if there exists a projective morphism $f:U\to T$ of separated schemes of finite type over $\Spec \Z$ and 
a reduced divisor $D$ on $U$ such that for any $(X,\Delta)\in \mathcal{S}$ defined over a field $k$, there is a morphism  
$\Spec k\to T$ such that $(U,D)\times_{T} \Spec k\simeq (X,\mathrm{Supp}(\Delta))$.
 
\end{enumerate}

\subsection{$\epsilon$-lc weak log del Pezzo surfaces}\label{ss reg dP prelim} 

\begin{dfn}
Fix a rational number ${1\geq}\;\epsilon>0$. 
Let $X$ be a normal surface and let $\Delta$ be an effective $\Q$-divisor 
such that $K_X+\Delta$ is $\Q$-Cartier. 
We say that $(X, \Delta)$ is {\em $\epsilon$-lc} if 
$\Coeff(\Delta_Y) \subset (-\infty, 1-\epsilon]$ 
(i.e., every coefficient of $\Delta_Y$ is $\leq 1-\epsilon$) 
for every projective birational morphism $f: Y \to X$ from a normal surface $Y$ and 
$\Q$-divisor $\Delta_Y$ defined by 
$K_Y + \Delta_Y = f^*(K_X+\Delta)$. 
In particular, $\Coeff(\Delta) \subset [0, 1-\epsilon]$. 

\end{dfn}

\begin{dfn}
We say that $(X, \Delta)$ is a {\em weak log del Pezzo surface} over a field $k$
if $X$ is a projective normal surface over $k$ and 
$\Delta$ is an effective $\Q$-divisor such that 
$H^0(X, \MO_X)=k$, 
$(X, \Delta)$ is klt, and 
$-(K_X+\Delta)$ is big and nef. 
\end{dfn}

In this paper, we frequently use the following result: 

\begin{lem}
Let $(X, \Delta)$ be an $\epsilon$-lc weak log del Pezzo surface, i.e., 
$(X, \Delta)$ is a  weak log del Pezzo surface such that $(X, \Delta)$ is $\epsilon$-lc. 
Take the minimal resolution $f: Y \to X$ and run a $K_Y$-MMP $g: Y \to Z$, 
where $Z$ denotes the end result. 
Define the effective $\Q$-divisor $\Delta_Y$ by $K_Y+\Delta_Y = f^*(K_X+ \Delta)$. Set $\Delta_Z := g_*\Delta_Y$. 
Then the following hold: 
\begin{enumerate}
\item Each of $(Y, \Delta_Y)$ and $(Z, \Delta_Z)$ is an $\epsilon$-lc weak log del Pezzo surface. 
\item There is a $K_Z$-Mori fibre space $\pi : Z \to B$. 
\end{enumerate}
\end{lem}

\begin{proof}
Let us show (1). 
Since $(X, \Delta)$ is an $\epsilon$-lc weak log del Pezzo surface, 
it follows from $K_Y+\Delta_Y = f^*(K_X+\Delta)$ and $\Delta_Y \geq 0$ 
that $(Y, \Delta_Y)$ is an $\epsilon$-lc weak log del Pezzo surface. 
As $-(K_Y+\Delta_Y)$ is nef and big, so is its push-forward $-g_*(K_Y+\Delta_Y) = -(K_Z+\Delta_Z)$. 
Then it is enough to show that $(Z, \Delta_Z)$ is $\epsilon$-lc, 
which follows from the fact that so is $(Y, \Delta_Y)$ and 
the MMP $g: Y \to Z$ is $(K_Y+\Delta_Y)$-non-positive. 
Thus (1) holds. 
The assertion (2) holds because $-K_Z = -(K_Z+\Delta_Z) + \Delta_Z$ is big. 
\end{proof}

\section{Bounded very ample divisor $H_Z$} 

\begin{lem}\label{l constant field degree}
Fix an integer $e_0 >0$ and 
let $k$ be a field of characteristic $p>0$ satisfying 
$[k:k^p]\leq p^{e_0}$. 
Let
$\varphi\colon C\to B$ be a finite surjective morphism of proper varieties over $k$ such that $B$ is normal and
$H^0(B,\MO_B)=k$. 
Then
$$
[H^0(C,\MO_C):k]\leq[K(C):K(B)]^{e_0}.
$$
\end{lem}

\begin{proof}
Let $L$ be the separable closure of $K(B)$ in $K(C)$.  
Set $k_C:=H^0(C,\MO_C)$ and $\ell$ be the separable closure of $k$ in $k_C$. 
Since $\ell/k$ is a finite separable extension and 
$B$ is a normal proper variety with $H^0(B, \MO_B)=k$, 
we see that $B \times_k \ell$ is a normal proper variety with $H^0(B \times_k \ell, \MO_{B \times_k \ell})=\ell$. 
By the universal property of fibre products, 
$\varphi :C \to B$ factors through $B \times_k \ell$, which implies 
that $K(B \times_k \ell) = K(B) \otimes_k \ell \subseteq L$. 
Therefore, we have
$$
[\ell:k]= [K(B) \otimes_k \ell:K(B)] =[K(B \times_k \ell): K(B)] \leq [L:K(B)].
$$

Set $p^a:=[K(C):L]$. 
For every $\zeta\in k_C$, 
the element $\zeta^{p^a}$ is separable over $K(B)$, and hence over
$K(B \times_k \ell)$. 
On the other hand, since
$k_C/\ell$ is purely inseparable, $\zeta^{p^a}$ is purely
inseparable over $K(B \times_k \ell)$. 
Therefore, $\zeta^{p^a}\in K(B \times_k \ell)$.
Since $\ell$ is algebraically closed in
$K(B \times_k \ell)$ and 
$\zeta^{p^a}$ is algebraic over
$\ell$, we obtain $\zeta^{p^a}\in \ell$.
Thus $k_C\subset \ell^{1/p^a}$. 
As $k \to \ell$ is \'etale, 
$$
[k_C:\ell]
\leq[\ell^{1/p^a}:\ell]
=[\ell:\ell^{p^a}] 
=[k : k^{p^a}] 
\leq p^{ae_0}
=[K(C):L]^{e_0} .
$$
To summarise, we  obtain
$$[k_C:k]=[k_C:\ell] \cdot [\ell:k]
\leq  [K(C):L]^{e_0}[L:K(B)]\leq [K(C):K(B)]^{e_0}.$$
\end{proof}

\begin{lem}\label{l bound K_Z^2}
Fix $e_0>0$. 
Then there exists $v_0>0$ such that 
if 
\begin{itemize}
    \item $k$ is a field of characteristic $p>0$ with $[k :k^p] \leq p^{e_0}$,
    \item 
$(X, \Delta)$ is a klt weak log del Pezzo surface over $k$,
\item $f: Y \to X$ is the minimal resolution of $X$, and 
\item 
$Z$ is the end result of a $K_Y$-MMP,
\end{itemize}
then we have $K_Z^2 \leq v_0$. 
\end{lem}

\begin{proof}
Let $\Delta_Y$ be the effective $\Q$-divisor 
defined by $K_Y + \Delta_Y = f^*(K_X+\Delta)$. 
For the induced morphism $g: Y \to Z$, set $\Delta_Z := g_*\Delta_Y$. 
Then each of $-(K_Y+\Delta_Y)$ and $-(K_Z+\Delta_Z)$ is nef and big. 
As $-K_Z$ is big, we have a $K_Z$-Mori fibre space 
$\pi : Z \to B$. 

Assume first that $-K_Z$ is nef. Let
$q\colon Z\to\ol{Z}$ be the anti-canonical contraction. Then
$\ol{Z}$ is a canonical del Pezzo surface and
$K_Z=q^*K_{\ol{Z}}$. In particular,
$K_Z^2=K_{\ol{Z}}^2$. 
By \cite[Proposition 3.4]{BM24} and \cite[Theorem 8.5 and Subsection 8.4(3)]{Tan21}, 
we have $K_Z^2=K_{\ol{Z}}^2\leq v_{\mathrm{can}}$ 
for some constant $v_{\mathrm{can}}=v_{\mathrm{can}}(e_0)$ depending only on $e_0$.

We may therefore assume that $-K_Z$ is not nef. In this case, 
$\dim B=1$. 
Take a prime divisor $\Gamma$ on $Z$ generating the extremal ray of $\NE(Z)$ not corresponding to $\pi: Z \to B$. 
Set $d_\Gamma:=[H^0(\Gamma,\MO_\Gamma):k]$ and $m_\Gamma:=[K(\Gamma):K(B)].$ 
Since $-K_Z$ is not nef, we have $K_Z\cdot\Gamma>0$ and the following hold for some integer $n \geq 0$: 
\begin{enumerate}
\item $K_Z^2
=
\frac{d_\Gamma}{m_\Gamma^2}
\left(
8m_\Gamma+4n(1-m_\Gamma)
\right)$ \cite[Lemma 5.5]{BM24}. 
\item $1 \leq m_{\Gamma} \leq 5$ \cite[Proposition 4.7]{BT22}. 
\item $d_{\Gamma} \leq m_{\Gamma}^{e_0+1}$ (Lemma \ref{l constant field degree}). 
\end{enumerate} 
Consequently,
$$
K_Z^2
\overset{{\rm (1)}}{=} 
\frac{d_\Gamma}{m_\Gamma^2}
\left(
8m_\Gamma+4n(1-m_\Gamma)
\right) 
\overset{{\rm (2)}}{\leq}
\frac{8d_\Gamma}{m_\Gamma}
\overset{{\rm (3)}}{\leq}
8m_\Gamma^{e_0}
\overset{{\rm (2)}}{\leq}
8\cdot5^{e_0}.
$$
Thus the assertion follows by setting $v_0:=
\max\left\{
v_{\mathrm{can}},
8\cdot5^{e_0}
\right\}$. 
\end{proof}

\begin{lem}\label{l MFS easy vanishing}
Let $Z$ be a regular projective surface and let $\pi :Z \to B$ be a $K_Z$-Mori fibre space with $\dim B =1$. 
Take an ample Cartier divisor $A_Z$ on $Z$. 
Then $H^1(Z, -nA_Z -N) =0$ for every integer $n \geq 3$ and nef Cartier divisor $N$. 
\end{lem}

\begin{proof}
Suppose that $H^1(Z, -nA_Z -N) \neq 0$ for some $n \geq 3$ and nef Cartier divisor $N$. 
Replacing $-nA_Z -N$ by a multiple, we may assume that 
$H^1(Z, -pnA_Z -pN)=0$. 
Then we obtain an $\alpha_{-nA_Z-N}$-torsor $\beta : Z' \to Z$. 
For the normalisation $\nu : \wt{Z} \to Z'$ and its conductor $C \geq 0$, we obtain 
$$
K_{\wt{Z}} +C \sim \nu^*K_{Z'} \sim \nu^*\beta^*(K_Z 
-(p-1)(nA_Z+N)). 
$$
Let $\wt{Z} \to \wt{B}$ be the Stein factorisation of 
the induced morphism $\wt{Z} \to B$. 
For the generic fibre $\wt{F}$ of $\wt{Z} \to \wt{B}$, we get 
$$
K_{\wt{F}} + C|_{\wt{F}} \sim \nu^*\beta^*(K_Z -
(p-1)(nA_Z+N))|_{\wt{F}}. 
$$
In particular, $-K_{\wt{F}}$ is ample and $n \leq 2$, which is absurd. 
\end{proof}

\begin{lem}\label{l MFS uniform very ample multiple}
Let $k$ be a field of characteristic $p>0$ and let $\pi\colon Z\to B$
be a $K_Z$-Mori fibre space from a regular projective surface $Z$ 
onto a regular projective curve $B$. 
Fix an integer $n \geq 0$ and a closed point $Q \in B$. 
Set $F := \pi^*Q$ and $A := -K_Z + (2n+1)F$.  
Assume that $-K_Z + nF$ is ample. 
Then $|4rA|$ is base point free
and $|12rA|$ is very ample for every integer $r\geq 16A^2$.
\end{lem}

\begin{proof}
We may assume that $H^0(Z, \MO_Z ) =H^0(B, \MO_B)=k$ and $k$ is an infinite field. 
Set $A' := -K_Z + nF$, which is an ample Cartier divisor on $Z$. 
For a closed point $R\in B$, set
$F_R:=\pi^*R$ and $d_R:=[k_R:k]$. 
Here the following property ($\star$)  holds. 
\begin{enumerate}
\item[($\star$)] If $R \in B$ is a closed point and $H$ is a nef Cartier divisor on $Z$ such that $H^1(Z, H-F_R)=0$, then $\Bs |H| \cap F_R = \emptyset$. 
\end{enumerate}
Indeed, ($\star$) follows from the exact sequence 
$$
H^0(Z, \MO_Z(H)) \to H^0(F_R, \MO_Z(H)|_{F_R}) \to H^1(Z, H-F_R)=0
$$
and the fact that $\MO_Z(H)|_{F_R}$ is globally generated \cite[Proposition 2.18]{BT22}.

\begin{claim}\label{claim Z}
The following hold: 
\begin{enumerate}
\item $\Bs |4A| \cap F =\emptyset$. 
\item 
If $R \in B$ is a closed point with $d_R \leq 16A^2$, then $\Bs|4rA| \cap F_R =\emptyset$. 
\end{enumerate}
\end{claim}

\begin{proof}
Let us show (1). 
By ($\star$) and Serre duality, it is enough to show $H^1(Z, K_Z -4A +F)=0$, 
which follows from Lemma~\ref{l MFS easy vanishing} and 
the following: 
$$
K_Z -4A + F = K_Z -3A -(-K_Z+(2n+1)F)+F = -3A +2K_Z - 2nF = -3A -2A'. 
$$
Thus (1) holds.

Let us show (2). 
By ($\star$) and Serre duality, it is enough to show $H^1(Z, K_Z -4rA +F_R)=0$. 
We have 
$$
\begin{aligned}
K_Z -4rA +F_R
&= K_Z -3rA -r(-K_Z+(2n+1)F)+F_R \\
&= -3rA -(r+1)(-K_Z+nF)+(-nr+n-r)F+F_R \\
&= -3rA -\bigl((r+1)A'+(r-1)nF +(rF-F_R)\bigr).
\end{aligned}
$$
By $r \geq 16A^2 \geq d_R$, $rF-F_R$ is nef, and hence so is 
$(r+1)A'+(r-1)nF +(rF-F_R)$.  
Then $H^1(Z, K_Z-4rA+F_R)=0$ by Lemma~\ref{l MFS easy vanishing}. 
Thus (2) holds.     
\end{proof}

Write $|4A|=|M|+D$, where $D$ is the fixed part.  
Each irreducible component of
$D$ is a fibre $F_R$, because it is disjoint from $F$ (Claim \ref{claim Z}(1)) and the fibres are
integral. For each such component,
$$
2d_R=A\cdot F_R\leq 
A\cdot (M+D) =4A^2.
$$
Since $|M|$ has no fixed components, $M$ is nef and
$$
M^2\leq M\cdot(4A)\leq 16A^2.
$$
Every closed point $P\in\Bs|M|$ satisfies $[k_P:k]\leq M^2$ by
intersecting two general members of $|M|$.
Thus $\pi(\Bs|4A|)$ consists of closed points of degree at most $16A^2$. 
Then $|4rA|$ is base point free by Claim \ref{claim Z}(2). 

Since $rA-K_Z$ is nef, 
we have $H^1(Z,4rA)=0$ by Serre duality and Lemma \ref{l MFS easy vanishing}. 
This, together with $H^2(Z,\MO_Z)=0$, implies that 
$\MO_Z(8rA)$ is $0$-regular
with respect to the globally generated ample invertible sheaf $\MO_Z(4rA)$. 
Then  $|12rA|$ is very ample by \cite[Proposition 11.3]{Tan21}.
\end{proof}

\begin{lem}\label{l bdd rho(Y) key}
Fix $0<\epsilon<1$, $e_0>0$, and $v_0>0$.
Then there exists $L_0 >0$ satisfying the following property: 

Let $k$ be a field of characteristic $p>0$ with $[k:k^p]\leq p^{e_0}$ and let $Z$ be a regular projective surface 
with $H^0(Z,\MO_Z)=k$ and $K_Z^2 \leq v_0$. 
Let $\Delta_Z=\sum_{i\in I}b_iE_i$ 
be an effective $\Q$-divisor satisfying $0\leq b_i\leq 1-\epsilon$ such that $-(K_Z+\Delta_Z)$ is nef and big {and $(Z,\Delta_Z)$ is klt}, where each $E_i$ is a prime divisor. 
Assume that $Z$ admits
a $K_Z$-Mori fibre space $\pi\colon Z\to B$.
Then there exists a very ample Cartier divisor $H_Z$ on $Z$ such that 
$K_Z+H_Z$ is nef and 
$$
\sum_{i \in I} b_id_i 
\leq \sum_{i \in I} b_i( H_Z \cdot E_{i}) 
\leq H_Z \cdot (-K_Z) \leq H_Z^2 \leq L_0 
$$
for $d_i:=[H^0(E^N_i,\MO_{E^N_i}):k]$, 
where $E_i^N$ denotes the normalisation of $E_i$. 
\end{lem}

\begin{proof}

\setcounter{step}{0} 
\begin{step}\label{s1 bdd rho(Y) key}
Let $k, Z, \Delta_Z,$ and $\pi : Z \to B$ be as in the statement. 
If $H_Z$ is an ample Cartier divisor on $Z$ such that $H_Z + K_Z$ is nef, then 
$$
\sum_{i \in I} b_id_i \leq \sum_{i \in I} b_i (H_Z \cdot E_i) \leq  H_Z \cdot (-K_Z) \leq H_Z^2.
$$
 
\end{step}

\begin{proof}[Proof of Step \ref{s1 bdd rho(Y) key}]
 
For each $i \in I$, 
let $\nu_i : E_i^N \to E_i$ denote the normalisation and 
 set $k_{E^N_i}:=H^0(E_i^N,\mathcal O_{E_i^N})$. Then,
$$d_i\leq d_i\deg_{k_{E^N_i}}(\nu_i^*(H_Z|_{E_i}))= \deg_k (\nu_i^*(H_Z|_{E_i}))= H_Z \cdot E_i.$$
Since $-(K_Z + \Delta_Z)$ is nef, 
it follows from $\Delta_Z = \sum_{i \in I} b_i E_{i}$ that 
$$\sum_{i \in I} b_id_i \leq \sum_{i \in I} b_i( H_Z \cdot E_{i}) = H_Z \cdot \Delta_Z \leq H_Z \cdot (-K_Z).$$ This completes the proof of Step \ref{s1 bdd rho(Y) key}.
\end{proof}

\begin{step}\label{s2 bdd rho(Y) key}
Let $k, Z, \Delta_Z,$ and $\pi : Z \to B$ be as in the statement. 
If $-K_Z$ is ample, then $H_Z := -12 K_Z$ is very ample and 
$$
\sum_{i \in I} b_id_i 
\leq \sum_{i \in I} b_i( H_Z \cdot E_{i}) 
\leq H_Z \cdot (-K_Z) \leq H_Z^2 \leq 144v_0. 
$$

\end{step}

\begin{proof}[Proof of Step \ref{s2 bdd rho(Y) key}]
Set $H_Z := -12K_Z$. 
Then $H_Z$ is very ample \cite[Theorem 1.1]{Tan24}, $H_Z+K_Z$ is nef, and $H_Z^2 = (12K_Z)^2 \leq 12^2 v_0$. 
Then the assertion follows from the previous Step. This completes the proof of Step \ref{s2 bdd rho(Y) key}.
\end{proof}

\begin{step}\label{s3 bdd rho(Y) key} 
The assertion holds if $-K_Z$ is not ample.

\end{step}

\begin{proof}[Proof of Step \ref{s3 bdd rho(Y) key}]
Assume that $-K_Z$ is not ample. 
In particular, $\dim B=1$. 
By \cite[Lemma 5.5]{BM24}, there exist an integer $n\geq 0$ and a
prime divisor $\Gamma$ such that
$$
\Gamma^2=-d_\Gamma n,
\qquad
K_Z\cdot\Gamma=d_\Gamma(n-2),
$$
and $\overline{\NE}(Z)$ is generated by the fibre ray and the ray
generated by $\Gamma$, 
where $d_\Gamma:=[H^0(\Gamma,\MO_\Gamma):k]$. 
Set $m_\Gamma:=[K(\Gamma):K(B)].$ 
As $-K_Z$ is not ample, we have $n \geq 2$ and $\Gamma^2 <0$. 

We now prove (i) and (ii) below. 
\begin{enumerate}
\renewcommand{\labelenumi}{(\roman{enumi})}
\item $n \leq 2/\epsilon$. 
\item There exists a closed point $P$ on $Z$ satisfying 
$d_P:=[k_P:k] \leq N_0:= 
\max\left\{
12^2v_0,\,
2\cdot5^{e_0+1}
\right\}$. 
\end{enumerate}

Let us show (i). 
 
Write $\Delta_Z=\alpha\Gamma+M$, where
$\Gamma\not\subset\operatorname{Supp}M$. Every prime divisor on
$Z$ distinct from $\Gamma$ is nef, and hence $M$ is nef. Therefore,
$-(K_Z+\alpha\Gamma)=-(K_Z+\Delta_Z)+M$ is nef. Since
$0\leq\alpha\leq 1-\epsilon$, we obtain
$$
\begin{aligned}
-2d_\Gamma
&=(K_Z+\Gamma)\cdot\Gamma \\
&=(K_Z+\alpha\Gamma)\cdot\Gamma
 +(1-\epsilon-\alpha)\Gamma^2+\epsilon\Gamma^2 \\
&\leq
\epsilon\Gamma^2
=
-\epsilon d_\Gamma n.
\end{aligned}
$$
Thus (i) holds.

Let us show (ii).
Assume first that $n=2$. Then $-K_Z$ is nef and big, and
$|-12K_Z|$ is base point free by \cite[Theorem 3.10]{BM24}. 
Fix a member $D\in|-12K_Z|$ and 
a prime divisor $C \subset \Supp D$ satisfying $-K_Z \cdot C >0$. 
As $|-12K_Z|$ is base point free, we can find $D' \in |-12K_Z|$ such that $C \not\subset \Supp D'$. 
For a closed point $P \in C \cap D'$, it holds that 

$$
[k_P:k] \leq C \cdot D' \leq D \cdot D' = 
12^2K_Z^2.
$$
Thus (ii) holds when $n=2$. 

Assume now that $n>2$. 
By
\cite[Proposition 4.7]{BT22}, we have $m_\Gamma\leq5$. Lemma
\ref{l constant field degree} gives
$d_\Gamma\leq m_\Gamma^{e_0+1}\leq5^{e_0+1}$.
By $(K_Z + \Gamma) \cdot \Gamma < (K_Z +\Delta_Z) \cdot \Gamma \leq 0$,  
$\Gamma$ is a conic on $\P^2_{k_{\Gamma}}$ and hence 
we can find a closed point $P$ on $\Gamma$ satisfying 
$[k_P:k]\leq  2d_\Gamma$. 
Then it holds that 

$$
d_P := [k_P:k]\leq 
2d_\Gamma
\leq
2\cdot5^{e_0+1}.
$$
This completes the proof of (ii). 

\medskip

Fix a closed point $P$ on $Z$ as in (ii). 
Set $Q:=\pi(P)$, $d_Q:=[k_Q:k]$, $F:=\pi^*Q$, and 
$$
A_Z:=-K_Z+(2n+1)F. 
$$
We have 
$$
m_{\Gamma} \cdot d_Q = F \cdot \Gamma = \dim_k H^0(F \cap \Gamma, \MO_{F \cap \Gamma}) \geq \dim_k H^0(\Gamma, \MO_{\Gamma})  =d_{\Gamma}. 
$$
Then Kleiman's criterion implies that $-K_Z+nF$ is ample, because 
$$
(-K_Z + nF) \cdot \Gamma 
=
-d_\Gamma(n-2)+nm_\Gamma d_Q \geq
-d_\Gamma(n-2)+nd_\Gamma
=
2d_\Gamma>0.
$$
{In particular, $A_Z = -K_Z + (2n+1)F$ is 
an ample Cartier divisor.} 
Moreover, $A_Z^2$ is uniformly bounded: 
$$
A_Z^2
=(-K_Z + (2n+1)F)^2 =K_Z^2+4(2n+1)d_Q
\leq v_0+4\left(\frac4\epsilon+1\right)N_0.
$$
Then Lemma \ref{l MFS uniform very ample multiple} enables us to find a uniform constant integer $n_0>0$ such that $n_0 A_Z$ is very ample. This completes the proof of Step \ref{s3 bdd rho(Y) key}.
\end{proof}
Steps \ref{s1 bdd rho(Y) key}, 
\ref{s2 bdd rho(Y) key}, 
\ref{s3 bdd rho(Y) key} complete the proof of Lemma \ref{l bdd rho(Y) key}. 
\end{proof}

\section{Bounded very ample divisor $H_Y$}

\begin{prop}\label{p bound rho(Y)}
Fix $\epsilon >0$ and $e_0>0$. 
 Then there exists an integer $\rho_0>0$ such that whenever we have
 \begin{itemize}
     \item a field $k$ of characteristic $p>0$ with $[k :k^p] \leq p^{e_0}$,
     \item an $\epsilon$-lc  weak log del Pezzo surface $(X, \Delta)$ over $k$,
     \item the minimal resolution $f:Y \to X$ of $X$,
 \end{itemize}
 then $\rho(Y) \leq \rho_0$.

\end{prop}

The following proof is similar to that of \cite[Proposition 5.11]{BM24}, which in turn follows the strategy of \cite[Theorem 1.8]{AlexeevMori}. 

\begin{proof}
We may assume $0 < \epsilon < 1$. We run a $K_Y$-MMP with outcome $g: Y \to Z$. 
\begin{itemize}
\item Let $\Delta_Y$ be the effective $\Q$-divisor on $Y$ defined by 
$K_Y+\Delta_Y = f^*(K_X+\Delta)$. 
Set $\Delta_Z := g_*\Delta_Y$. 
In particular, each of $-(K_Y+\Delta_Y)$ and $-(K_Z+\Delta_Z)$ is nef and big. 
\item Let $\Delta_Y = \sum_{i \in I} b_iE_i$ and 
$\Delta_Z := \sum_{ i \in I_Z} b_iE_{i, Z}$ be the irreducible decompositions, 
where $I_Z := \{ i \in I \,|\, E_{i, Z} \neq 0\}$ and $E_{i, Z} := g_*E_i$. 
\item 
Pick an effective $\Q$-divisor $D$ on $X$ such that 

\begin{itemize}[label=$\circ$]
\item $-(K_X+\Delta) \sim_{\Q} D$, 
\item $(X, \Gamma_X := \Delta +D)$ is $\epsilon$-lc, and  
\item $\Supp D$ is a regular prime divisor contained in the regular locus $X_{\reg}$. 
\end{itemize}
{Here we can find such a $\Q$-divisor $D$  by applying the Bertini theorem after taking the birational contraction $X \to \ol{X}$ induced by $-(K_X+\Delta)$.} 
\item Let $\Gamma_Y$ be the effective $\Q$-divisor on $Y$ defined by 
$K_Y+\Gamma_Y = f^*(K_X+\Gamma_X)$. Set $\Gamma_Z := g_*\Gamma_Y$.  
In particular, $K_X  +\Gamma_X \sim_{\Q} 0$, $K_Y+\Gamma_Y \sim_{\Q} 0$, 
and $K_Z + \Gamma_Z \sim_{\Q} 0$. 
\end{itemize}
We have a decomposition 
$$
g: Y \xrightarrow{\psi} W \xrightarrow{\varphi} Z
$$
such that the following hold for $\nu := \epsilon/2$: 
\begin{enumerate}
\item 
$\varphi$ is a composition of blowups at closed points $P$ 
with $\mult_P(\wt{\Gamma}_Z) \geq \nu$, 
where $\wt{\Gamma}_Z$ denotes the strict transform of $\Gamma_Z$, and 
\item 
$\psi$ is a composition of blowups at closed points $P$ 
with $\mult_P(\wt{\Gamma}_Z) < \nu$. 
\end{enumerate}

For every $i\in I$, set $d_i:=[H^0(E^N_i,\MO_{E^N_i}):k]$. 
By adjunction, 
we have $(K_Y+E_i)\cdot E_i\geq-2[H^0(E_i,\MO_{E_i}):k] \geq d_i$. 
Since $-(K_Y+\Delta_Y)$ is nef, we have
$$0 \geq (K_Y+\Delta_Y)\cdot E_i \geq (K_Y+b_iE_i)\cdot E_i =(K_Y+E_i)\cdot E_i-(1-b_i)E_i^2 \geq-2d_i-(1-b_i)E_i^2.$$
Therefore,
$$ E_i^2\geq-\frac{2d_i}{1-b_i} \geq-\frac{2d_i}{\epsilon}.$$

{Since $f^*D$ is a nef irreducible effective $\Q$-divisor, 
$f^*D$ is not contracted by the MMP $g: Y \to Z$, and hence $g_*^{-1}g_*f^*D = f^*D$.} 
Thus we have 
$$g_*^{-1}\Gamma_Z = g_*^{-1}g_*\Gamma_Y = g_*^{-1}g_*(\Delta_Y +f^*D) =g_*^{-1}g_*\left(\sum_{i \in I}b_i E_i +f^*D\right) = \sum_{i \in I_Z}b_iE_i + f^*D,$$
which implies 
$$(g_*^{-1}\Gamma_Z)^2 = ( \sum_{i \in I_Z}b_iE_i + f^*D)^2 \geq ( \sum_{i \in I_Z}b_iE_i)^2  \geq \sum_{i \in I_Z} b_i^2 E_i^2.$$ 
Since $0\leq b_i\leq 1-\epsilon$, we obtain
$$
(g_*^{-1}\Gamma_Z)^2
\geq
\sum_{i\in I_Z}b_i^2E_i^2  \geq
-\frac{2}{\epsilon}\sum_{i\in I_Z}b_i^2d_i 
$$
$$
\geq
-\frac{2(1-\epsilon)}{\epsilon}
\sum_{i\in I_Z}b_id_i \geq -\frac{2(1-\epsilon)}{\epsilon}W_0, 
$$
for some constant $W_0>0$ (Lemma \ref{l bdd rho(Y) key}). 

Set $\nu:=\epsilon/2$. After each blow-up occurring in $\varphi$,
the self-intersection of the strict transform of $\Gamma_Z$
decreases by at least $\nu^2$. Since
$\Gamma_Z^2=K_Z^2\leq v_0$, we obtain 
$$
\rho(W/Z) \leq \frac{1}{\nu^2 }\left(\Gamma_Z^2 - (g_*^{-1}\Gamma_Z)^2 \right) \leq \frac{1}{\nu^2}
\left(
v_0+\frac{2(1-\epsilon)}{\epsilon}W_0
\right)
=:R_0.
$$
The remainder of the proof of \cite[Proposition 5.11]{BM24} works
without change, after replacing the bound
$8/(\epsilon\nu^2)$ there by $R_0$. 
\end{proof}

\begin{rem}\label{r BM gap}
Note that the proof of \cite{BM24} contains a logical gap. 
Indeed, they implicitly assume that $d_i=1$, which does not seem to follow directly from the assumptions.  
\end{rem}

\begin{cor}\label{c bdd Cartier index}
Fix $e_0>0$ and $\epsilon>0$. 

Then there exists a positive integer $m_0$ 
such that $m_0K_X$ is Cartier 
for every field $k$ of characteristic $p>0$ with $[k:k^p]\leq p^{e_0}$ and 
every $\epsilon$-lc weak log del Pezzo surface $(X, \Delta)$ over $k$.
\end{cor}

\begin{proof}
Let $f:Y\to X$ be the minimal resolution. By
Proposition \ref{p bound rho(Y)}, there exists a 
constant $\rho_0$, depending only on $\epsilon$ and $e_0$, 
such that $\rho(Y)\leq \rho_0$. 
Since $X$ is $(\epsilon/2)$-klt,
the assertion  follows from \cite[Lemma 5.9]{BM24}, which imposes no geometrically integral assumption.
\end{proof}

\begin{lem}\label{l one blowup very ample}
Let $T$ be a regular projective surface and let $\sigma : S \to T$ be the blowup at a closed point $P$. 
Take a very ample Cartier divisor $H$ on $T$. 
Then $|n\sigma^*H - E|$ is very ample for 
every integer $n \geq  [k_P:k] +1$, 
where $E$ denotes the $\sigma$-exceptional prime divisor. 
\end{lem}
\begin{proof}
Set $d:=[k_P:k]$ and let $T \subset \P^N_k$ be the closed embedding induced by $|H|$.  
By applying \cite[Example 1.8.30]{Laz04} to $P_{\overline{k}}$ and using that Castelnuovo-Mumford regularity is invariant under field extension, we deduce that the ideal sheaf $\cI_{P/\P^N_k}$ of $\MO_{\P^N_k}$ is $d$-regular.  
Therefore, its homogeneous ideal $I_{P/\P^N_k}=\bigoplus_{m \geq 0} H^0(\mathbb{P}^N_k,  \cI_{P/\P^N_k}(m))$ 
of the graded ring $R_{\P^N_k}:=\bigoplus_{m \geq 0}H^0(\mathbb{P}^N_k, 
\MO_{\P^N_k}(m))$ 
is 
generated in degrees at most $d$. 
Let $\pi : R_{\P^N_k} \twoheadrightarrow R_T$ be the surjective graded $k$-algebra homomorphism induced by $T \subset \P^N_k$. 
Then $I_{P/T} := \pi(I_{P/\P^N_k})$ is generated in degrees at most $d$. 
Applying \cite[Lemma 1.1(2)]{CH97} to $(R_T, I_{P/T})$, we conclude
that $|n\sigma^*H-E|$ is very ample for every $n\geq d+1$.
\end{proof}

\begin{lem}\label{l residue bound}
Fix $e_0>0$ and $\epsilon>0$. 
Then there exists  $d_0>0$ which satisfies the following property: 

If $k$ is a field of characteristic $p>0$ with $[k:k^p] \leq p^{e_0}$, 
$(X, \Delta)$ is an $\epsilon$-lc weak log del Pezzo surface over $k$, 
$f: Y \to X$ is the minimal resolution of $X$, and 
$P$ is  the blowup centre of a blowup appearing in a $K_Y$-MMP $Y \to Z$, then  
$$
[k_P:k] \leq d_0. 
$$
\end{lem}

\begin{proof}
We use the factorisation
$g\colon Y\xrightarrow{\psi}W\xrightarrow{\varphi}Z$
appearing in the proof of Proposition \ref{p bound rho(Y)} and set
$\nu:=\epsilon/2$.

If $S$ is a regular projective surface and 
$h\colon S'\to S$ is the blowup at a closed point $P$ of $S$, 
then the following holds for every $\mathbb Q$-divisor $D$ on $S$: 
$$
D^2-(h_*^{-1}D)^2 = [k_P:k](\mult_PD)^2.
$$
By the proof of Proposition \ref{p bound rho(Y)}, 
there exists a constant $W_0>0$ satisfying 
$$
\nu^2
\sum_{P\text{ a centre of }\varphi }[k_P:k]
\leq 
\Gamma_Z^2-(g_*^{-1}\Gamma_Z)^2
\leq
v_0+\frac{2(1-\epsilon)}{\epsilon}W_0.
$$
Consequently, if $P$ is a centre of a blowup
occurring in $\varphi$, then 
$$
[k_P :k ] \leq \sum_{P\text{ a centre of }\varphi}[k_P:k]
\leq \frac{1}{\nu^2}\left(v_0+\frac{2(1-\epsilon)}{\epsilon}W_0\right) =: d_0. 
$$

We now claim that every centre $Q$ of a blowup in $\psi$ satisfies $k_Q\cong k_P$ for some centre $P$ which occured in $\varphi$.  The argument of \cite[Proposition 5.11]{BM24} shows that every blowup in $\psi$ is the blowup of a node in the exceptional divisor in the previous sequence of blowups.  The residue field of a node is isomorphic to the residue field of the point which was blown up to create it, giving the claim.  As a result, we have $[k_Q:k]\leq d_0$ for centres of blowups in $\psi$. 

\begin{lem}\label{l Y intersection numbers}
Fix $e_0>0$ and $\epsilon>0$. 
Then there exists $M_0>0$ satisfying the following property: 

Let $k$ be a field of characteristic $p>0$ with $[k:k^p] \leq p^{e_0}$ and 
let $(X, \Delta)$ be an $\epsilon$-lc weak log del Pezzo surface over $k$. 
Take the minimal resolution $f: Y \to X$. 
Then there exists a very ample Cartier divisor $H_Y$ on $Y$ such that $K_Y+H_Y$ is nef and $H_Y^2 \leq M_0$. 
\end{lem}

\begin{proof}
Let $k$ and $f: Y \to X$ be as in the statement.  
We run a $K_Y$-MMP: 
$$
g: Y := Y_{\ell} \xrightarrow{\sigma_{\ell-1}} Y_{\ell-1} 
\xrightarrow{\sigma_{\ell-2}}  \cdots \xrightarrow{\sigma_2} Y_2 \xrightarrow{\sigma_1} Y_1=:Z, 
$$
where $Z$ denotes its end result. 

Here there exists a constant integer $d_0>0$ such that 
$\sigma_i : Y_{i+1} \to Y_{i}$ is the blowup 
at a closed point $P_{i}$ with $[k_{P_{i}} : k ] \leq d_0$ (Lemma \ref{l residue bound}). 
By Lemma \ref{l bound K_Z^2} and Lemma \ref{l bdd rho(Y) key}, there exists a very ample Cartier divisor $H_Z$ on $Z$ such that $K_Z + H_Z$ is nef and $H_Z^2 \leq L_0$ for some constant $L_0$ depending only on $\epsilon$ and $e_0$. 
We define $H_{Y_1}, H_{Y_2}, ..., H_{Y_{\ell}}$ by the following recursive conditions: 
$$
H_{Y_1} := H_Z \qquad \text{and}\qquad 
H_{Y_{i+1}} := (d_0+1) \sigma^*_iH_{Y_{i}} -E_{i+1}. 
$$
Then each $H_{Y_i}$ is very ample by Lemma \ref{l one blowup very ample}. 
We have 
$$
K_{Y_{i+1}} + H_{Y_{i+1}} = (\sigma^*_iK_{Y_{i}} +E_{i+1}) + ( (d_0+1) \sigma^*_iH_{Y_{i}} -E_{i+1})
= \sigma^*_i(K_{Y_{i}} + H_{Y_i} + d_0H_{Y_i}). 
$$
Hence each $K_{Y_i} + H_{Y_i}$ is nef. 
We have 
$$
H_{Y_{i+1}}^2 = ( (d_0+1) \sigma^*_iH_{Y_{i}} -E_{i+1})^2 = (d_0+1)^2 H^2_{Y_{i}} +E_{i+1}^2 \leq 
(d_0+1)^2 H^2_{Y_{i}}. 
$$
For $H_Y := H_{Y_{\ell}}$, we obtain $H_Y^2 = H_{Y_{\ell}}^2 \leq  ((d_0+1)^2)^{\ell-1} H_{Y_1}^2 
\leq (d_0+1)^{2\rho_0} L_0 =:M_0$, 
where $\rho_0$ is a constant satisfying $\rho(Y) \leq \rho_0$ (Proposition \ref{p bound rho(Y)}). 
\end{proof}

\section{Proof of the main theorem}

\subsection{Boundedness of $h^1(\MO_X)$}

\begin{lem}\label{l vanish -4A}
Let $X$ be a projective normal $\Q$-factorial surface and 
let $A$ be a nef and big Cartier divisor. 
Then the following hold: 
\begin{enumerate}
\item $K_X+3A$ is pseudo-effective. 
\item If $K_X$ is not big, then $H^1(X, -nA)=0$ for every integer $n \geq 4$. 
\end{enumerate}
\end{lem}

The assertion follows from the same argument as in 
\cite{KT26}, but we here provide a proof for the sake of completeness. 

\begin{proof}
Let us show (1). 
Taking the minimal resolution, we may assume that $X$ is regular. 
Using \cite[Theorem 1.1]{Tan18b}, the problem is reduced to the case when $k$ is algebraically closed. 
Again by taking the minimal resolution, we may assume that 
$k$ is algebraically closed and $X$ is smooth. 

Suppose that $K_X+3A$ is not pseudo-effective. 
We run a $(K_X+3A)$-MMP $\varphi: X \to X'$, which is a $K_X$-MMP. 
Then we have the resulting Mori fibre space $\pi : X' \to B$, 
which leads to a contradiction, because 
$$
0> (K_{X'}+3\varphi_*A) \cdot \ell \geq -3 + 3 =0 
$$
for a line $\ell$ (resp.\ a $\pi$-fibre $\ell$) when 
$\dim B=0$ and $X' = \P^2$ (resp.\ $\pi$ is a $\P^1$-bundle). 
Thus (1) holds. 

Let us show (2). 
Taking the minimal resolution, we may assume that $X$ is regular. 
Suppose that $H^1(X, -nA) \neq 0$ for some $n\geq 4$. 
Enlarging $n$, we may assume that $H^1(X, -nA) \neq 0$ and 
$H^1(X, -npA) =0$ \cite[Theorem 3.8]{Tan18m}. 
Let $f: Y \to X$ be a non-trivial $\alpha_{-nA}$-torsor and take the normalisation: 
$$
g: Z \xrightarrow{\nu} Y \xrightarrow{f} X. 
$$
Note that $Z$ is $\Q$-factorial \cite[Lemma 2.5]{Tan18b}. 
Then $K_Z +C \sim \nu^*K_Y$ and $K_Y \sim f^*(K_X -n(p-1)A)$. 
Hence 
$$
K_Z + 3g^*A + C + (n(p-1)-3)g^*A \sim g^*K_X. 
$$
By (1), $K_Z+3g^*A$ is pseudo-effective. 
Since $n(p-1)-3 \geq 4 \cdot (2-1)-3 >0$, 
the left hand side $K_Z + 3g^*A + C + (n(p-1)-3)g^*A$ is big. 
Then the right hand side $g^*K_X$ is big, and hence $K_X$ is big, which is absurd. 
Thus (2) holds. 
\end{proof}

\begin{prop}\label{p h1 bound}
Fix $e_0>0$ and $\epsilon>0$. 
Then there exists $h_0$ such that $h^1(X, \MO_X) \leq h_0$ 
for every field of characteristic $p>0$ with $[k:k^p] \leq p^{e_0}$ and 
an $\epsilon$-lc weak log del Pezzo surface $(X, \Delta)$ over $k$. 
\end{prop}

\begin{proof}
Let $k$ and $(X, \Delta)$ be as in the statement. 
Let $f: Y \to X$ be the minimal resolution. 
As $X$ is klt, we have $h^1(X, \MO_X ) = h^1(Y, \MO_Y)$.
Fix a constant $M_0>0$ and very ample Cartier divisor $H_Y$ on $Y$ such that 
$H_Y^2 \leq M_0$ as in  Lemma \ref{l Y intersection numbers}. 
By Lemma \ref{l vanish -4A}, we have $H^1(Y, -4H_Y)=0$. 
It holds that 
$$
0 \leq h^0(Y, -4H_Y) +h^2(Y, -4H_Y) = \chi(Y, -4H_Y) 
$$
$$
= \chi(Y, \MO_Y) + \frac{1}{2}(-4H_Y) \cdot 
( -4H_Y  - K_Y) \leq  \chi(Y, \MO_Y)+8 H_Y^2, 
$$
which implies 
$$
h^1(X, \MO_X)  =h^1(Y, \MO_Y) 
 \leq 1 + 8 H_Y^2 \leq 1 + 8M_0 =:h_0, 
$$
as required. 
\end{proof}

\subsection{Boundedness of curves on $Y$}

\begin{lem}\label{l Cartier descent}
Let $f:  S \to T$ be a projective birational morphism of 
klt surfaces. 
Take a Weil divisor $D$ on $T$ such that $f^*D$ is Cartier. 
Then $D$ is Cartier. 
\end{lem}

\begin{proof}
The same argument as in 
\cite[Lemma 2.1]{CTW17} works by using
\cite[Theorem 4.4(3)]{Tan18m}. 
\end{proof}

\begin{lem}\label{l canonical Q-factorial index}
Fix an integer $r_0>0$.
Then there exists an integer $q_0=q_0(r_0)>0$ satisfying the
following property.

Let $k$ be a field, let $X$ be a canonical surface over $k$, 
and let $f\colon Y\to X$ be its minimal resolution.
Assume that $\Ex(f)$ has at most $r_0$ irreducible components.
Then $q_0D$ is Cartier for every Weil divisor $D$ on $X$.
\end{lem}

\begin{proof}
The statement follows from the classification of the local class groups of rational double points in terms of their dual graphs in  \cite{Lip69}.  
Indeed, any singular point $x\in X$ is a rational double point by \cite[Proposition 3.9]{ST20}.  Then the order of the local class group at $x$ is at most $r_0+1$ by the table in \cite[p. 258]{Lip69}.  It follows that we can take $q_0=(r_0+1)!$.
\end{proof}

\begin{lem}\label{l bounded curves on Y}
Fix $0<\epsilon<1$, $e_0>0$, and $M_0>0$. 
Then there exists $M_1>0$ satisfying the following property:

Let $k$ be a field of characteristic $p>0$ satisfying
$[k:k^p]\leq p^{e_0}$ and let $(X,\Delta)$ be an
$\epsilon$-lc weak log del Pezzo surface over $k$ such that 
$\Coeff(\Delta) \subset [\epsilon, 1-\epsilon]$. 

Let $f\colon Y\to X$ be the minimal resolution of $X$ and define
the effective $\Q$-divisor $\Delta_Y$ by
$K_Y+\Delta_Y=f^*(K_X+\Delta)$.
Let $H_Y$ be an ample Cartier divisor on $Y$ such that
$K_Y+H_Y$ is nef and $H_Y^2\leq M_0$. 
Then 
$$
H_Y\cdot C\leq M_1
$$
for every prime divisor $C\subset\Supp\Delta_Y\cup\Ex(f)$.
\end{lem}

\begin{proof}
{Let us treat the case when $C \subset \Supp \Delta_Y$. 
Let $b$ be the coefficient of $C$ in $\Delta_Y$. 
By 
$$
b H_Y \cdot C \leq H_Y\cdot\Delta_Y \leq H_Y \cdot (-K_Y) \leq H_Y^2 \leq M_0, 
$$
it is enough to find a uniform constant $\beta>0$ satisfying $b \geq \beta$. 
If $C \not\subset \Ex(f)$, 
then $b \geq \epsilon$. 
Hence we may assume that $C \subset \Ex(f)$. 
Set $x:= f(C)$, which is a non-regular closed point of $X$. 
If $x \in X$ is a non-canonical singularity, 
then we have $b \geq 1/m_0$ for a constant integer $m_0>0$ such that 
$m_0K_X$ is Cartier 
(Corollary \ref{c bdd Cartier index}). 
If $x \in X$ is a canonical singularity, 
then $x \in \Supp \Delta$ and the $\Q$-factorial index $n_0$ is uniformly bounded (Lemma \ref{l canonical Q-factorial index}), 
and hence we get $b \geq \epsilon \cdot (1/n_0)$.}

In what follows, assume $C \not\subset \Supp \Delta_Y$. 
In particular, $C \subset \Ex(f)$, $K_Y \cdot C =0$, and $f(C) \not\in \Supp \Delta$. 
As $H_Y$ is ample, we get 
$-C^2 = 2h^0(C, \MO_C) \leq 2 H_Y \cdot C.$

\begin{claim}
There exist a constant $\delta>0$, depending only on $e_0, \epsilon, M_0$, and a $\Q$-Cartier 
$\Q$-divisor $L$ on $Y$ such that 
\begin{enumerate}
\item $L \cdot C=0$, 
\item $L^2 \geq \delta$, and 
\item $0 \leq H_Y \cdot L \leq M_0$. 
\end{enumerate}
\end{claim}

\begin{proof}
Run a $(-K_X)$-MMP
$\varphi\colon X\to X'$ and set $h:=\varphi\circ f$:
$$
h : Y \xrightarrow{f} X \xrightarrow{\varphi} X'. 
$$
Then $-K_{X'}$ is nef and big. 
Since the MMP $\varphi: X \to X'$ is  $-(K_X+\Delta)$ non-negative, 
$(X', \Delta')$ and $(X', 0)$ are $\epsilon$-lc for $\Delta' := \varphi_*\Delta$. 
In particular, $X'$ is an $\epsilon$-lc weak del Pezzo surface. 
For $L := -h^*K_{X'}$, (1) holds. 
As the Cartier index of $K_{X'}$ is uniformly bounded 
(Corollary \ref{c bdd Cartier index}), (2) holds. 

By $H_Y \cdot L \geq 0$, it suffices to show $H_Y \cdot L \leq M_0$. 
Since $f: Y \to X$ is the minimal resolution and $\varphi : X \to X'$ is a $(-K_X)$-MMP, we have 
$$
K_Y \leq f^*K_X \leq f^*\varphi^*K_{X'} = -L, 
$$
which implies 
$$
H_Y \cdot L \leq
H_Y \cdot (-K_Y) \leq H_Y^2 \leq M_0. 
$$
This completes the proof of Claim.
\end{proof}

Set
$H_Y^\perp:=H_Y-\frac{H_Y\cdot L}{L^2}L$.
Then $H_Y^\perp\cdot L=0$. 
By (1), both $H_Y^\perp$ and $C$ belong to
$L^\perp$. Applying the Cauchy--Schwarz inequality 
to the positive definite bilinear form $(D, D') \mapsto -(D \cdot D')$  on $L^\perp$, we obtain
$$
\begin{aligned}
(H_Y\cdot C)^2
&=
\left(
\left(
H_Y-\frac{H_Y\cdot L}{L^2}L
\right)\cdot C
\right)^2 \\
&=
(-(H_Y^\perp\cdot C))^2 \\
&\leq
\bigl(-(H_Y^\perp)^2\bigr)(-C^2) \\
&=
-\left(
H_Y-\frac{H_Y\cdot L}{L^2}L
\right)^2(-C^2) \\
&=
-\left(
H_Y^2
-2\frac{(H_Y\cdot L)^2}{L^2}
+\frac{(H_Y\cdot L)^2}{L^2}
\right)(-C^2) \\
&=
\left(
\frac{(H_Y\cdot L)^2}{L^2}-H_Y^2
\right)(-C^2) \leq \frac{(H_Y\cdot L)^2}{L^2}\cdot  (-C^2).
\end{aligned}
$$
To summarise, 
$$
(H_Y \cdot C)^2 \leq 
\frac{(H_Y\cdot L)^2}{L^2}\cdot  (-C^2) \leq 
\frac{M_0^2}{\delta} \cdot (2H_Y \cdot C), 
$$
which implies $H_Y \cdot C \leq (2M_0^2)/\delta$.

\end{proof}

\begin{lem}\label{l h1 boundary curve}
Let $X$ be a projective normal $\Q$-factorial surface and let
$\Delta$ be an effective $\Q$-divisor such that
$-(K_X+\Delta)$ is nef and $\Coeff(\Delta)\subset[0,1]$.
Let $C$ be a prime divisor on $X$ and let $H$ be an ample Cartier divisor  on $X$. 
Then 
$$
h^1(C,\MO_C)
\leq(H\cdot C)^2 + 
2H\cdot C.
$$
\end{lem}

\begin{proof}
Let $\nu\colon C^N\to C$ be the normalization, and let
$\ol{D}\subset C$ and $D\subset C^N$ be the conductor subschemes.
Since $C^N$ is regular, $D$ can be regarded as an effective Cartier
divisor on $C^N$. The conductor exact sequence
$$
0\longrightarrow \MO_C
\longrightarrow
\nu_*\MO_{C^N}\oplus\MO_{\ol{D}}
\longrightarrow
\nu_*\MO_D
\longrightarrow 0
$$
yields
$h^1(C,\MO_C)
\leq
h^1(C^N,\MO_{C^N})+\deg D$.

Let $\mu\colon C^N\to X$ be the induced morphism.  
By the same argument as in \cite[Adjunction formula 5.3]{Kee99}, we have $\mu^*(K_X+C)\sim_{\Q}K_{C^N}+D+E$ for some effective $\Q$-divisor
$E$ on $C^N$. 
Using the Riemann--Roch theorem on $C^N$, we obtain
$$
\begin{aligned}
(K_X+C)\cdot C
&=
\deg K_{C^N}+\deg D+\deg E\\
&=
2h^1(C^N,\MO_{C^N})
-2h^0(C^N,\MO_{C^N})
+\deg D+\deg E.
\end{aligned}
$$
Therefore,
$$
\begin{aligned}
h^1(C,\MO_C)
&\leq h^1(C^N,\MO_{C^N})+\deg D\\
&\leq
2h^1(C^N,\MO_{C^N})+\deg D+\deg E\\
&=
(K_X+C)\cdot C
+2h^0(C^N,\MO_{C^N}).
\end{aligned}
$$
\end{proof}

For the coefficient $b$ of $C$ in $\Delta$, it holds that 
$$
0 \geq (K_X+\Delta) \cdot C \geq (K_X+bC) \cdot C = (K_X+C) \cdot C -(1-b)C^2.
$$
Since $H$ is ample, the Hodge index theorem gives
$C^2\leq (H\cdot C)^2/H^2$.
As $0\leq b\leq1$, it follows that
$$
\begin{aligned}
h^1(C,\MO_C)
&\leq (K_X+C)\cdot C
+2h^0(C^N,\MO_{C^N})\\
&\leq (1-b) C^2 + 2H \cdot C \\
&\leq 1 \cdot \frac{(H\cdot C)^2}{H^2} +2 H \cdot C \leq (H \cdot C)^2 + 2H \cdot C. 
\end{aligned}
$$
This proves the assertion.
\end{proof}

\begin{prop}\label{p bounded curves on Y}
Fix $0<\epsilon<1$ and $e_0>0$. 
Then there exists $N_0>0$ satisfying the following property:

Let $k$ be a field of characteristic $p>0$ satisfying
$[k:k^p]\leq p^{e_0}$ and let $(X,\Delta)$ be an
$\epsilon$-lc weak log del Pezzo surface over $k$ such that 
$\Coeff(\Delta) \subset [\epsilon, 1-\epsilon]$. 
Let $f\colon Y\to X$ be the minimal resolution of $X$ and define
the effective $\Q$-divisor $\Delta_Y$ by
$K_Y+\Delta_Y=f^*(K_X+\Delta)$. 
Then there exists a very ample Cartier divisor $H_Y$ on $Y$  
such that $K_Y+H_Y$ is nef, 
$$
H_Y^2 \leq N_0, \qquad 
H_Y \cdot C \leq N_0, \qquad 
h^1(C, \MO_C) \leq N_0
$$
for every  prime divisor $C\subset\Supp\Delta_Y\cup\Ex(f)$.
\end{prop}

\begin{proof}
Let $k$, $(X, \Delta)$, and $(Y, \Delta_Y)$ be as in the statement. 
Let $M_0$ and $H_Y$ be as in Lemma \ref{l Y intersection numbers}. 
In particular, $M_0>0$ is a constant, 
$H_Y$ is very ample, $K_Y+H_Y$ is nef, and $H_Y^2 \leq M_0$.  
Fix a prime divisor $C\subset\Supp\Delta_Y\cup\Ex(f)$. 
By Lemma \ref{l bounded curves on Y}, we can find a constant $M_1>0$, depending only on $e_0$ and $\epsilon$, 
such that $H_Y \cdot C \leq M_1$. 
It suffices to find a constant $M_2>0$, depending only on $e_0$ and $\epsilon$, such that $h^1(C, \MO_C) \leq M_2$, 
which follows from Lemma \ref{l h1 boundary curve}. 

\end{proof}

\subsection{Boundedness of $\epsilon$-lc weak log del Pezzo surfaces}

\begin{thm}\label{t BAB main}
Fix $e_0>0$ and $\epsilon>0$. 
Then $\epsilon$-lc weak log del Pezzo surfaces $(X, \Delta)$ over fields $k$ of characteristic $p>0$ with $[k:k^p] \leq p^{e_0}$ and $\Coeff(\Delta) \subset [\epsilon, 1-\epsilon]$ are log bounded.
\end{thm}

\begin{proof}
Take a constant $N_0>0$
as in Proposition \ref{p bounded curves on Y}. 
Let $k$ and $(X, \Delta)$ be as in the statement. 
Let $f: Y \to X$ be the minimal resolution of $X$ and 
define the effective $\Q$-divisor $\Delta_Y$ by $K_Y + \Delta_Y = f^*(K_X+\Delta)$. 
By Proposition \ref{p bounded curves on Y}, 
there exists  a very ample Cartier divisor $H_Y$ on $Y$ 
such that $K_Y+H_Y$ is nef, 
$H_Y^2\leq N_0$,  
$H_Y\cdot C\leq N_0$, and $h^1(C,\MO_C)\leq N_0$ 
for every prime divisor
$C\subset\Supp\Delta_Y\cup\Ex(f)$.
Let $\Ex(f) = \bigcup_{i=1}^r E_i$ and $\Delta=\sum_{j=1}^s\delta_jD_j$ be the irreducible decompositions. 
Set $D_{j,Y} := f_*^{-1}D_j$, which is  the strict transform of $D_j$ on $Y$.

\setcounter{step}{0}

\begin{step}\label{s1 BAB main}
The tuples $\left(
Y,H_Y,(E_i)_{1\leq i\leq r},
(D_{j,Y})_{1\leq j\leq s}
\right)$
form a bounded family.
\end{step}

\begin{proof}[Proof of Step \ref{s1 BAB main}]
The pairs $(Y,H_Y)$ form a bounded family. 
Indeed, there are only finitely many possibilities for 
the Hilbert polynomials 
$$
\chi(Y, tH_Y ) = \chi(Y, \MO_Y) + \frac{1}{2}\cdot (tH_Y) \cdot (tH_Y -K_Y), 
$$
because $H_Y \cdot (-K_Y) \leq  H_Y^2 \leq N_0$ and 
$h^1(Y, \MO_Y)$ is bounded (Proposition \ref{p h1 bound}). 

By Proposition \ref{p bound rho(Y)}, the integer $r$ is bounded.  
Since both $-(K_Y+\Delta_Y)$ and $K_Y+H_Y$ are nef, we have
$$
s\epsilon 
\leq \sum_{j=1}^s\delta_j(H_Y\cdot D_{j,Y})
\leq 
H_Y\cdot\Delta_Y
\leq H_Y\cdot(-K_Y)
\leq H_Y^2
\leq N_0.
$$
Hence $s$ is also bounded. 
Moreover, for every prime divisor
$C\subset\Supp\Delta_Y\cup\Ex(f)$, the Hilbert polynomial of $C$
is given by 
$$
\chi(C,\MO_C(tH_Y))
=
t(H_Y\cdot C)+h^0(C,\MO_C)-h^1(C,\MO_C).
$$
Since
$h^0(C,\MO_C)\leq H_Y\cdot C\leq N_0$
and $h^1(C,\MO_C)\leq N_0$, only finitely many such Hilbert
polynomials occur. 
Consequently, the tuples
$\left(
Y,H_Y,(E_i)_{1\leq i\leq r},
(D_{j,Y})_{1\leq j\leq s}
\right)$
form a bounded family. This completes the proof of Step \ref{s1 BAB main}.
\end{proof}

\begin{step}\label{s2 BAB main}
There are finitely many possibilities for the intersection matrices $M := (E_i \cdot E_j)_{1\leq i,j\leq r}$ 
defined by the $f$-exceptional prime divisors $E_1, ..., E_r$. 
\end{step}

\begin{proof}[Proof of Step \ref{s2 BAB main}]
As $r$ is bounded, it is enough to show that 
there are finitely many possibilities for each entry $E_i \cdot E_j$. 
For the coefficient $0 \leq b_i \leq 1-\epsilon$ of $E_i$ in
$\Delta_Y$, it holds that 
$$
0 \geq (K_Y+\Delta_Y) \cdot E_i \geq (K_Y+b_iE_i) \cdot E_i = (K_Y+E_i) \cdot E_i -(1-b_i)E_i^2,
$$
which implies 
$$
-E_i^2 \leq \frac{-(K_Y+E_i) \cdot E_i}{1-b_i}  \leq  
 \frac{2h^0(E_i, \MO_{E_i})}{1-b_i}  \leq \frac{2H_Y \cdot E_i}{\epsilon} \leq \frac{2N_0}{\epsilon}. 
$$
Hence $-E_i^2$ is bounded for every $i$. 
Since $M = (E_i \cdot E_j)_{1\leq i,j\leq r}$ is negative definite, 
we obtain $(E_i\cdot E_j)^2<E_i^2E_j^2 \leq (2N_0/\epsilon)^2$ when $i \neq j$. This completes the proof of Step \ref{s2 BAB main}.
\qedhere
\end{proof}

\begin{step}\label{s3 BAB main}
There exist integers $q_0>0$ and $K_0>0$, depending only on $\epsilon$ and $e_0$, 
such that $q_0f_*H_Y$ is an ample Cartier divisor and the 
integers $d_1, ..., d_r$ defined by 
$$
q_0H_Y - \sum_{i=1}^r d_iE_i = f^*f_*(q_0H_Y)
$$
satisfy $|d_1| \leq K_0, ..., |d_r| \leq K_0$. 
\end{step}

\begin{proof}[Proof of Step \ref{s3 BAB main}]
It is easy to see that $f_*H_Y$ is an ample $\Q$-Cartier divisor. 
It suffices to find a constant $q_0>0$ such that $q_0f_*H_Y$ is Cartier. 
We have $H_Y = f^*f_*H_Y + \sum_{i=1}^r c_i E_i$ 
for some $c_1, ..., c_r \in \Q$. 
Taking the intersections with $E_1, ..., E_r$, it follows from Cramer's rule  that 
$c_i \det M \in \Z$ for $M:=(E_i \cdot E_j)_{1 \leq i,j\leq r}$. 
By the previous Step, there exists a constant integer $q_0>0$ such that $q_0c_1, ..., q_0c_r \in \Z$. 
For $d_i := q_0 c_i \in \Z$, we get 
$q_0H_Y - \sum_{i=1}^r d_i E_i = f^*(q_0f_*H_Y)$ is Cartier and hence so is $q_0f_*H_Y$ (Lemma \ref{l Cartier descent}). 
Since $d_1, ..., d_r$ are determined by $(H_Y \cdot E_i)_{1 \leq i \leq r}$ and the intersection matrix $M = (E_i \cdot E_j)$, 
we can find a constant $K_0>0$ satisfying $|d_i| \leq K_0$ for every $i$. This completes the proof of Step \ref{s3 BAB main}.
\end{proof}

\begin{step}\label{s4 BAB main}
$(X, \Delta)$ is log bounded. 
\end{step}

\begin{proof}[Proof of Step \ref{s4 BAB main}]
Since there are only finitely many possibilities for each $d_i$, 
we may fix $d_1, ..., d_r$ as in the previous Step. 
We have a flat projective morphism $\rho : \cY \to S$ 
of quasi-projective $\Z$-schemes, 
together with $(\cH, (\cE_i)_{1 \leq i \leq r}, (\cD'_{j})_{1 \leq j \leq s})$, 
such that the quadraple $(Y, H_Y, (E_i), (D_{j, Y}))$ constructed above is a fibre. 
Set 
$$
\cL := \MO_{\cY}(q_0\cH  - \sum_{i=1}^r d_i \cE_i), 
$$
which is an invertible sheaf on $\cY$. 
For the quadruple $(Y, H_Y, (E_i), (D_{j, Y}))$ and 
the corresponding point $s \in S$,   
we set $L_s := \MO_Y(q_0H_Y-\sum_{i=1}^r d_iE_{i}) = \cL|_Y$. 
Then $L_s = f^*\MO_X(q_0f_*H_Y)$ and 
the Serre vanishing theorem enables us to find an integer $\nu_s>0$, depending on $s \in S$, 
such that $L_s^{\otimes \nu_s}$ is base point free and  
$$
H^{>0}(Y, L_s^{\otimes \nu}) \simeq H^{>0}(X, \nu q_0f_*H_Y) =0 
$$
for every $\nu \geq \nu_s$. 
Then 
$(\rho_*\cL^{\otimes \nu_s}) \otimes k(s) \to H^0(Y, L_s^{\otimes \nu_s})$ is surjective, and hence 
$\rho^*\rho_*\cL^{\otimes \nu_s} \to \cL^{\otimes \nu_s}$ 
is surjective around the fibre $\cY_s =Y$. 
By noetherian induction, 
we can find a constant $\nu_0 >0$ such that 
$\rho^*\rho_*\cL^{\otimes \nu_0} \to \cL^{\otimes \nu_0}$ is surjective and 
$H^1(X, \nu_0q_0f_*H_Y)=0$, 
after ignoring fibres of $\cY \to S$ not corresponding to $(Y, H_Y, (E_i), (D_{j, Y}))$. 
Then $A_X := \nu_0q_0f_*H_Y$ is an ample base point free Cartier divisor on $X$. 
By \cite[Proposition 11.3]{Tan21} applied for $L := 2A_X$ 
and $H:=A_X$, 
we see that $3A_X$  is a very ample Cartier divisor.

There are only finitely many possibilities for $\chi(X, 3tA_X)$, 
because $h^1(X, \MO_X)$ is bounded (Proposition \ref{p h1 bound}) and we have 
$$
A_X^2 = (\nu_0q_0f_*H_Y)^2 = 
\nu_0^2(q_0H_Y - \sum_{i=1}^r d_iE_i)^2,
$$
$$
A_X \cdot (-(K_X+\Delta)) \leq f^*A_X \cdot (-(K_Y+\Delta_Y)) 
\leq f^*A_X \cdot (-K_Y) \leq f^*A_X \cdot H_Y  = A_X^2/\nu_0q_0, 
$$
where $(q_0H_Y - \sum_{i=1}^r d_iE_i)^2$ is bounded, because so are 
$|d_1|, ..., |d_r|$ and 
$(Y, H_Y, (E_i), (D_{j, Y}))$. 
Hence $\{ (X, A_X)\}$ form a bounded family.

Fix an irreducible component $D_j$ of $\Delta$. 
It is enough to show that there are finitely many possibilities for 
the Hilbert polynomial $\chi(D_j, 3tA_X)$. 
It holds that 
$$
\delta_j(A_X \cdot D_j) \leq A_X \cdot \Delta \leq A_X \cdot (-K_X).  
$$
As $\{(X, A_X)\}$ is bounded, $A_X \cdot (-K_X)$ is bounded, 
and hence $A_X \cdot D_i$ is also bounded. 
Then $h^1(D_i, \MO_{D_i})$ is bounded by Lemma \ref{l h1 boundary curve}. This completes the proof of Step \ref{s4 BAB main}.
\end{proof}
Step \ref{s4 BAB main} completes the proof of Theorem \ref{t BAB main}. 
\end{proof}

\begin{rem}\label{r lower bound is needed}
The upper bound condition $\Coeff(\Delta) \subset (-\infty, 1-\epsilon]$ in Theorem \ref{t BAB main} follows from the $\epsilon$-lc assumption. 
The lower bound condition $\Coeff(\Delta) \subset 
[\epsilon, \infty)$ can not be dropped from Theorem \ref{t BAB main}  even over an algebraically closed field $k$. 

Indeed, 
$$
\left\{ \left(\P^2_k, \sum_{i=1}^n \frac{1}{n}L_i\right) 
\,\middle| \, n \geq 2\right\}
$$
is  a family of $(1/2)$-lc log del Pezzo surfaces which is not log bounded,  as $n$ is not bounded. 
Here  $L_1, L_2, ...$ are simple normal crossing lines. 

\end{rem}

\bibliographystyle{alpha}
\bibliography{reference.bib}

\end{document}